\documentclass[11pt]{amsart}
\usepackage{amsmath,amssymb,mathtools}
\usepackage[margin=26mm]{geometry}
\usepackage{booktabs,array}
\usepackage{tikz}
\usetikzlibrary{arrows.meta,positioning}
\usepackage[hidelinks]{hyperref}
\newtheorem{theorem}{Theorem}[section]
\newtheorem{proposition}[theorem]{Proposition}
\newtheorem{lemma}[theorem]{Lemma}
\newtheorem{corollary}[theorem]{Corollary}
\theoremstyle{definition}
\newtheorem{definition}[theorem]{Definition}
\newtheorem{example}[theorem]{Example}
\newtheorem{problem}[theorem]{Future Problem}
\theoremstyle{remark}
\newtheorem{remark}[theorem]{Remark}
\newcommand{\SL}{\mathrm{SL}}
\newcommand{\PSL}{\mathrm{PSL}}
\newcommand{\Z}{\mathbb Z}
\newcommand{\tr}{\operatorname{tr}}
\newcommand{\eps}{\varepsilon}
\newcommand{\mon}[1]{\langle #1\rangle_{\mathrm{mon}}}

\title[Optimal ASM realizations of ancestor diamonds]{Ancestor Diamonds in the Positive Modular Monoid:\\
Optimal Convex Realizations in Alternating Sign Matrix Posets}
\author{Takeyoshi Kogiso}
\address{Department of Mathematics, Josai University, 1-1 Keyakidai, Sakado, Saitama 350-0295, Japan}
\email{kogiso@josai.ac.jp}
\date{December 25, 2026}
\begin{document}
\begin{abstract}
We study simultaneous order-convex embeddings of two-sided word refinements into the threshold posets of alternating sign matrices (ASMs). The refinement, called an ancestor diamond, inserts one letter at each end of a positive modular word. For the complete depth-$h$ family rooted at the empty word, the least ambient ASM order is $3h+2$ for $h\ge2$, even without independence of the two extensions; at depth one the minimum is $4$, while the independent (separable) minimum is $5$. The separable minimum is $3h+2$ at every depth. For a general central word we give an orientation-dependent upper bound. For a constant word of length $m\ge1$ we determine both minima exactly: they equal $m+3h+2$ for $m\le h$ and $m+2h+2$ for $m>h$. We also give an optimal example outside the three-coordinate slice. The proof uses rigidity of convex chains and constraints imposed by successive changes of orientation. We connect these realizations with multivariable order-ideal polynomials, giving a rank-two refinement with coherent monomial gauges. The arithmetic background includes a first-return free generating set for the positive commutator monoid and its rational generating function. The classical free-monoid, Farey and Markov constructions serve as background rather than claims of novelty.
\end{abstract}
\maketitle

\section{Introduction}
The positive elementary matrices
\[
 R=\begin{pmatrix}1&1\\0&1\end{pmatrix},\qquad
 L=\begin{pmatrix}1&0\\1&1\end{pmatrix}
\]
occur naturally in continued fractions, Farey tessellations and Conway--Coxeter friezes. The Stern--Brocot tree is a one-sided construction, whereas this article considers the simultaneous insertion of letters at both ends of a positive word. This leads to a four-child refinement of a unimodular matrix viewed geometrically as a diamond. The term \emph{ancestor diamond} will mean the specific labelled construction in Section~\ref{sec:diamond}, rather than an arbitrary solution of a unimodular equation.

The construction extends the author's work with Wakui on rational tangles and zigzag friezes \cite{KW1,KW2}. The underlying free monoid is classical (see Nathanson \cite{Nathanson,NathansonFree} and Han, Masuda, Singh and Thiel \cite{Han}). Their forests use one-sided actions; ours removes or inserts both outer letters, producing a synchronous four-child refinement with three roots. The resulting forest and its bilinear Farey formula are elementary consequences of this setup; the latter belongs to the framework of $\SL_2$-tilings \cite{MOT,Short}.

Our main question is extremal: how small can a single ASM threshold poset be while containing convex copies of every path in a finite refinement family, retaining the parent path in each child? In contrast to realizing paths separately, all descendants must be compatible at shared ancestors. We distinguish the additional condition of two-sided independence (separability). The rank matrix method of Kantarc\i{} O\u{g}uz \cite{Oguz} and the author's interval extraction approach \cite{KogisoInterval} provide algebraic background; the extremal simultaneous realization problem is the focus here. All transfer, extraction and threshold-poset facts used below are established in the text.

The main contributions are:
\begin{itemize}
\item An exact minimum for compatible families rooted at the empty word, with or without separability (Theorems~\ref{thm:sharpasm} and \ref{thm:nonsep}). The proof of the unrestricted lower bound for $h\ge2$ uses mixed orientations already at depth one and their forced continuations.
\item An orientation-dependent upper bound for general central words, and exact minima for all nonempty constant words (Theorem~\ref{thm:asm} and Corollary~\ref{cor:constant-words}). The minimum changes from $m+3h+2$ to $m+2h+2$ when the length $m$ exceeds the depth $h$. A four-coordinate example shows that the three-coordinate construction need not be optimal for mixed words.
\item A two-sided multivariable refinement of boundary-state matrices with compatible diagonal gauges (Theorem~\ref{thm:gaugegrid}), relating simultaneous convex embeddings and interval extraction.
\item An explicit first-return series for the positive commutator monoid (Theorem~\ref{thm:returns}), included as the main arithmetic enumeration accompanying the construction.
\end{itemize}
The other arithmetic counts are included for comparison, not as deep enumeration theorems. The uniform-weight Markov trace equation is identified explicitly with the author's earlier result \cite{KogisoMarkov}, rather than asserted as a new equation.

\section{The positive monoid and ancestor diamonds}\label{sec:diamond}
Set $G=\SL_2(\Z)$ and let $E=I_2$. Throughout, $G^+$ includes matrices with zero entries:
\[
 G^+=\{M\in G:M_{ij}\ge0\}.
\]
For a word $w$ in $R,L$, let $M(w)$ denote its matrix product, and let $|w|$ denote its length.
\begin{lemma}[Classical free-monoid property; \cite{NathansonFree,Han}]\label{lem:free}
The map $w\mapsto M(w)$ identifies the free monoid $\{R,L\}^*$ with $G^+$.
\end{lemma}
\begin{proof}
For $M=\left(\begin{smallmatrix}a&b\\c&d\end{smallmatrix}\right)\ne E$, the two columns are componentwise comparable. Indeed, if $a>b$ and $d>c$, then
$1=ad-bc\ge b+c+1$, with equality forcing $M=E$.
The opposite strict crossing gives a negative determinant. For comparable columns, exactly one of the operations of subtracting one column from the other preserves nonnegativity; these operations are right multiplication by $R^{-1}$ or $L^{-1}$. The sum of the entries decreases and the process terminates at $E$. This gives existence and uniqueness of a positive word.
\end{proof}

\begin{definition}
For $M=\left(\begin{smallmatrix}a&b\\c&d\end{smallmatrix}\right)\in G^+$, its \emph{diamond} $\Diamond(M)$ is the square of entries rotated counterclockwise by $45^\circ$, with labels $b,a,d,c$ at the top, left, right and bottom, respectively. Define the four children by
\[
 \Phi_{X,Y}(M)=XMY,\qquad X,Y\in\{L,R\}.
\]
The top, left, right and bottom children are $LML,LMR,RML,RMR$, in that order.
\end{definition}
\begin{theorem}[Diamond refinement]\label{thm:local}
A diamond is subdivided into four diamonds by inserting the sum of the endpoints at every side midpoint and the sum of all four entries at the centre. In array notation the refinement is
\[
 \mathcal T_1(M)=\begin{pmatrix}
 a&a+b&b\\
 a+c&a+b+c+d&b+d\\
 c&c+d&d
 \end{pmatrix}.
\]
Its four adjacent $2\times2$ blocks are precisely the children, and all have determinant one.
\end{theorem}
\begin{proof}
The blocks, in ordinary matrix order, are
\[
\begin{array}{ll}
 LMR=\begin{pmatrix}a&a+b\\a+c&s\end{pmatrix},&
 LML=\begin{pmatrix}a+b&b\\s&b+d\end{pmatrix},\\[5pt]
 RMR=\begin{pmatrix}a+c&s\\c&c+d\end{pmatrix},&
 RML=\begin{pmatrix}s&b+d\\c+d&d\end{pmatrix},
\end{array}
\qquad s=a+b+c+d.
\]
Multiplicativity of the determinant proves the claim.
\end{proof}
\begin{figure}[ht]
\centering
\begin{tikzpicture}[scale=1.75]
\begin{scope}[rotate=45]
\fill[blue!6] (1,-1) rectangle (2,0);
\fill[teal!9] (0,-1) rectangle (1,0);
\fill[gray!10] (0,-2) rectangle (1,-1);
\fill[orange!10] (1,-2) rectangle (2,-1);
\draw[thick] (0,0) rectangle (2,-2);
\draw (1,0)--(1,-2) (0,-1)--(2,-1);
\node at (.5,-.5) {$LMR$};\node at (1.5,-.5) {$LML$};
\node at (.5,-1.5) {$RMR$};\node at (1.5,-1.5) {$RML$};
\foreach \x/\y/\txt in {0/0/a,1/0/{a+b},2/0/b,0/-1/{a+c},1/-1/s,2/-1/{b+d},0/-2/c,1/-2/{c+d},2/-2/d}
{\node[fill=white,inner sep=1pt,font=\footnotesize] at (\x,\y) {$\txt$};}
\end{scope}
\end{tikzpicture}
\caption{A labelled ancestor diamond and its four children; $s=a+b+c+d$.}
\label{fig:diamond}
\end{figure}
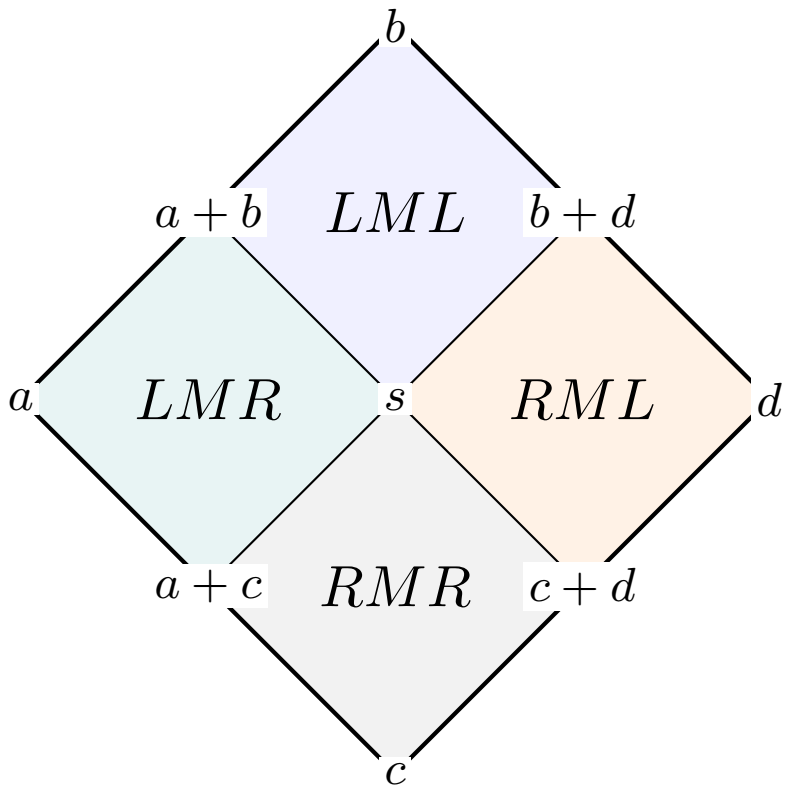

\begin{definition}
For a positive word $w=X_1\cdots X_m$ of length $m\ge2$, define its ancestor by
\[
 \pi(M(w))=X_1^{-1}M(w)X_m^{-1}=M(X_2\cdots X_{m-1}).
\]
No ancestor is defined for $E,L,R$.
\end{definition}
\begin{theorem}[Ancestor diamond forest]\label{thm:forest}
Every $N\in G^+$ of word length at least two has precisely one parent and three distinct siblings. The directed graph on $G^+$ with edges $M\to XMY$ is the disjoint union of three full rooted quaternary trees with roots $E,L,R$. A word of even length $2k$ belongs to the identity tree; a word of odd length $2k+1$ belongs to the tree rooted at its middle letter. Each tree has $4^k$ vertices at depth $k$.
\end{theorem}
\begin{proof}
By Lemma~\ref{lem:free}, the initial letter, terminal letter and interior word of $N$ are uniquely determined. Hence the four children of a matrix are distinct, and the ancestor relation is functional away from the three roots. Each ancestor step decreases length by two. Iterating removes the outer letters and terminates at the stated root. Counting the four choices at each step proves the last assertion.
\end{proof}
The ancestor can also be computed without finding the entire word. Subtract the smaller row from the larger row, using $L^{-1}$ or $R^{-1}$ on the left, and then subtract the smaller column from the larger column, using the corresponding inverse on the right. At word length at least two both steps are uniquely determined by nonnegativity. The parent diamond has twice the geometric side length of each child in the midpoint subdivision. Unimodularity alone, without the prescribed midpoint rule or positivity, would not provide a unique completion of arbitrary labels.

\begin{example}
Write
\[
 A=RL=\begin{pmatrix}2&1\\1&1\end{pmatrix},\qquad
 B=R^2L^2=\begin{pmatrix}5&2\\2&1\end{pmatrix}.
\]
Then $\pi(B)=A$, $\pi(A)=E$, and the four children of $A$ are
\[
 \begin{array}{c|cccc}
 &LAL&LAR&RAL&RAR\\ \hline
 &\begin{pmatrix}3&1\\5&2\end{pmatrix}&
 \begin{pmatrix}2&3\\3&5\end{pmatrix}&
 \begin{pmatrix}5&2\\2&1\end{pmatrix}&
 \begin{pmatrix}3&5\\1&2\end{pmatrix}.
 \end{array}
\]
Only $RAL=B$ belongs to the Cohn monoid defined in Section~\ref{sec:modular}.
\end{example}

\section{Iterated refinement and Farey vectors}
Let $V_0=E$, and form $V_{n+1}$ by inserting $u+v$ between every pair $u,v$ of consecutive rows of $V_n$. Thus
\[
 V_1=\begin{pmatrix}1&0\\1&1\\0&1\end{pmatrix},
 \qquad V_2=\begin{pmatrix}1&0\\2&1\\1&1\\1&2\\0&1\end{pmatrix}.
\]
These are the vector versions of successive Stern--Brocot mediant subdivisions. Write $v_i$ for row $i$ of $V_n$, indexed from $0$ to $2^n$. They satisfy $\det(v_i,v_{i+1})=1$.

\begin{theorem}[Bilinear refinement formula]\label{thm:refine}
The array obtained by $n$ successive simultaneous diamond subdivisions of $M\in G^+$ is
\[
 \mathcal T_n(M)=V_n M V_n^t.
\]
It has size $(2^n+1)\times(2^n+1)$, rank two, and all adjacent two-by-two minors equal one. For $i<i'$ and $j<j'$, its arbitrary two-by-two minor is
\[
 T_{ij}T_{i'j'}-T_{ij'}T_{i'j}
 =\det\begin{pmatrix}v_i\\v_{i'}\end{pmatrix}
  \det\begin{pmatrix}v_j\\v_{j'}\end{pmatrix}.
\]
The $4^n$ adjacent cells are exactly the depth-$n$ descendants of $M$, each appearing once.
\end{theorem}
\begin{proof}
Let $I_n$ be the rectangular insertion matrix implementing insertion of consecutive row sums, so $V_{n+1}=I_nV_n$. The local rule of Theorem~\ref{thm:local} gives $\mathcal T_{n+1}=I_n\mathcal T_nI_n^t$. Induction yields the formula. Since $V_n$ has full column rank and $M$ is invertible, the array has rank two. The submatrix on rows $i,i'$ and columns $j,j'$ factors as the product of the corresponding two row vectors, $M$, and the transpose of the two column vectors. Taking determinants proves the formula and its adjacent version. The descendant assertion follows from the local rule and Theorem~\ref{thm:forest}.
\end{proof}

\begin{figure}[ht]
\centering
\begin{tikzpicture}[scale=.85]
\begin{scope}[rotate=45]
\draw[step=1,gray] (0,-4) grid (4,0);
\draw[thick] (0,0) rectangle (4,-4);
\foreach \i/\row in {0/{1,2,1,1,0},1/{2,5,3,4,1},2/{1,3,2,3,1},3/{1,4,3,5,2},4/{0,1,1,2,1}}{
\foreach \val [count=\j from 0] in \row {
\node[fill=white,inner sep=1.5pt] at (\j,-\i){\val};}}
\end{scope}
\end{tikzpicture}
\caption{The sixteen cells of $\mathcal T_2(E)=V_2V_2^t$.}
\label{fig:refinement}
\end{figure}
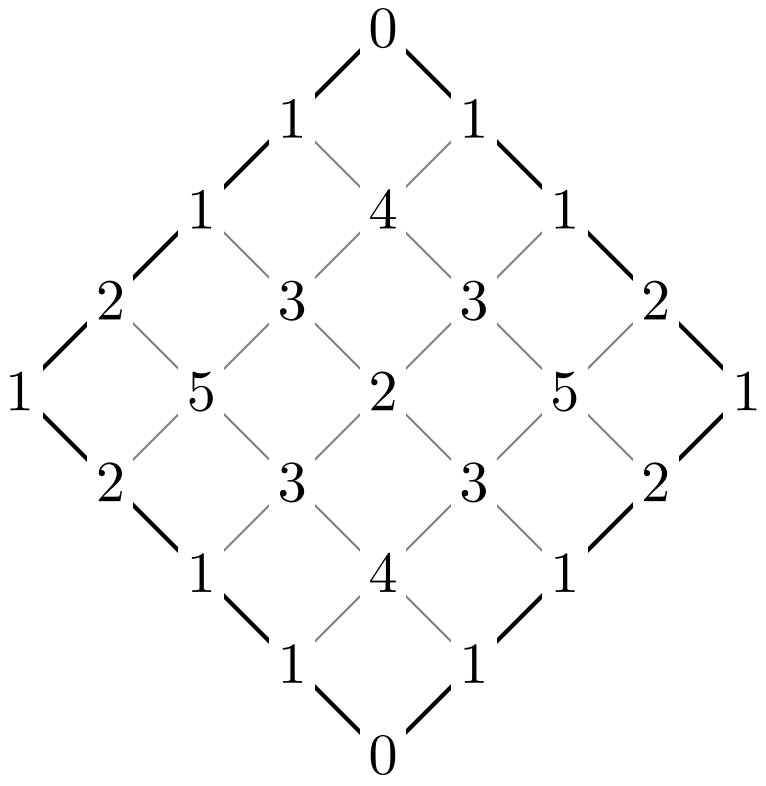
\begin{corollary}
All three-by-three minors vanish. At any fixed depth $n$, the outermost corner labels suffice to recover the whole array within this refinement family.
\end{corollary}
\begin{proof}
The first statement follows from rank two. The extreme rows of $V_n$ are $(1,0)$ and $(0,1)$; consequently the extreme corners of $\mathcal T_n(M)$ are the entries of $M$. The theorem recovers all remaining entries.
\end{proof}
This is a finite tame $\SL_2$-array in the sense of the adjacent determinant and rank conditions. It is not necessarily a Conway--Coxeter frieze: the latter has additional boundary and periodicity requirements. The Farey interpretation in \cite{MOT,Short} provides the natural setting for the bilinear formula.

\section{Interval polynomials and multivariable ancestor diamonds}\label{sec:interval}
We recall the endpoint-state formalism and prove the specific facts used here. The rank matrices of oriented posets of Kantarc\i{} O\u{g}uz \cite[Sections 3--5, 8--9]{Oguz} already encode endpoint constraints and multiplication; the related extraction framework appears in \cite{KogisoInterval}. Our contribution is not the transfer formula for a single path but the simultaneous two-sided refinement, compatible monomial gauges and optimal convex ASM realization.
For a finite poset $P$, write $\mathcal I(P)$ for its order ideals and
$F_P(\mathbf y)=\sum_{I\in\mathcal I(P)}\prod_{i\in I}y_i$.

\subsection{Boundary matrices and the ancestor operation}
Associate to $w=X_1\cdots X_m$ the path $Q(w)$ on $m+1$ vertices,
numbered consecutively, with edge $i\to i+1$ for $X_i=L$ and
$i\leftarrow i+1$ for $X_i=R$. An arrow points from the smaller to the
larger element of the poset. This convention fixes the orientation
independently of continued-fraction conventions.
Write $F_{[a,b]}$ for the order-ideal polynomial of the induced interval
of vertices $[a,b]$ (not necessarily an order interval).
Let $D_i=\partial/\partial y_i$, $Z_i$ denote evaluation at $y_i=0$, and
put $\Delta_t=\operatorname{diag}(1,t)$.

\begin{definition}[Boundary-state matrix]
For $a<b$, define
\[
 \mathcal B_{a,b}=
 \begin{pmatrix}
 Z_a Z_b F_{[a,b]} & Z_a D_b F_{[a,b]}\\
 D_a Z_b F_{[a,b]} & D_a D_b F_{[a,b]}
 \end{pmatrix}.
\]
The two row and column indices record the endpoint occupations $0,1$;
their weights have been removed. For a singleton we use
$\mathcal B_{a,a}=E$ as a transfer identity, not as a matrix of two
independent endpoint occupations.
\end{definition}
For distinct endpoints,
$F_{[a,b]}=(1,y_a)\mathcal B_{a,b}(1,y_b)^t$.
For a singleton the correct expression is $1+y_a$.
By summing over all interior occupations,
\begin{equation}\label{eq:transfer}
 \mathcal B_{a,b}=X_a \Delta_{y_{a+1}}X_{a+1}\cdots
 \Delta_{y_{b-1}} X_{b-1},
 \qquad \det\mathcal B_{a,b}=\prod_{a<i<b}y_i.
\end{equation}
Indeed, an entry of $L$ excludes the occupation state $(0,1)$ and
an entry of $R$ excludes $(1,0)$; the diagonal factors supply exactly
the weights of the interior vertices. Consequently
$\mathcal B_{1,m+1}(\mathbf 1)=M(w)$, including the empty-word convention.
For comparison with \cite[Definition 3.1]{Oguz}, at uniform weight $q$ and with distinct endpoints put $C=\Delta_q\mathcal B(q)\Delta_q$. Its entries are the generating functions for the four exact occupation pairs, with endpoint weights included. The downward rank matrix in that reference is
\[
 \triangledown\mathfrak R_q=
 \begin{pmatrix}1&1\\1&0\end{pmatrix} C
 \begin{pmatrix}1&0\\1&-1\end{pmatrix}.
\]
Indeed its first row sums over both left states, its second row selects left state zero, its first column sums over both right states and its second column selects right state one with a minus sign. Thus the formalisms are related by invertible changes of basis and removal of endpoint weights. The same counting argument works with independent weights. We use exact states to make the common boundary gauges of the four-child operation explicit.

\begin{theorem}[Ancestor--extraction compatibility]\label{thm:extraction}
Let $w$ have length $m\ge2$, with initial and terminal letters $X,Y$.
Then the ancestor of $M(w)$ is the specialization at all weights one
of $\mathcal B_{2,m}$. Moreover $F_{[2,m]}=\mathcal X_{X,Y}F_{[1,m+1]}$,
where the four extraction operators are
\[
\begin{array}{c|cccc}
(X,Y)&(L,L)&(L,R)&(R,L)&(R,R)\\\hline
\mathcal X_{X,Y}&D_1Z_{m+1}&D_1D_{m+1}&
 Z_1Z_{m+1}&Z_1D_{m+1}.
\end{array}
\]
Iteration recovers the interval polynomial at each ancestor until
one or two vertices remain. More generally, every nonempty interval
is reached by one-sided endpoint extractions.
\end{theorem}
\begin{proof}
A left endpoint is a source if $X=L$ and a sink if $X=R$;
a right endpoint is a sink if $Y=L$ and a source if $Y=R$.
Every ideal of the remaining path extends uniquely to an ideal
containing a deleted source, or not containing a deleted sink.
These two operations are $D_i$ and $Z_i$, respectively. The endpoints are nonadjacent
when $m\ge2$, so the indicated deletions commute and leave the
interior path. The remaining orientation word is obtained by removing
the first and last letters, which proves the claim by
Theorem~\ref{thm:forest}. The singleton convention handles $m=2$.
\end{proof}

\begin{figure}[ht]
\centering
\begin{tikzpicture}[node distance=18mm and 30mm,>=Stealth]
\node (a) {$F_{[1,m+1]}$};
\node[right=of a] (b) {$M(w)$};
\node[below=of a] (c) {$F_{[2,m]}$};
\node[below=of b] (d) {$\pi(M(w))$};
\draw[->] (a)--node[above,font=\small] {$\mathcal B(\mathbf1)$}(b);
\draw[->] (c)--node[below,font=\small] {$\mathcal B(\mathbf1)$}(d);
\draw[->] (a)--node[left,font=\small] {$\mathcal X_{X,Y}$}(c);
\draw[->] (b)--node[right,font=\small] {$\pi$}(d);
\end{tikzpicture}
\caption{The central interval extraction is compatible with ancestor refinement;
the horizontal maps include the endpoint conventions.}
\label{fig:commuting}
\end{figure}
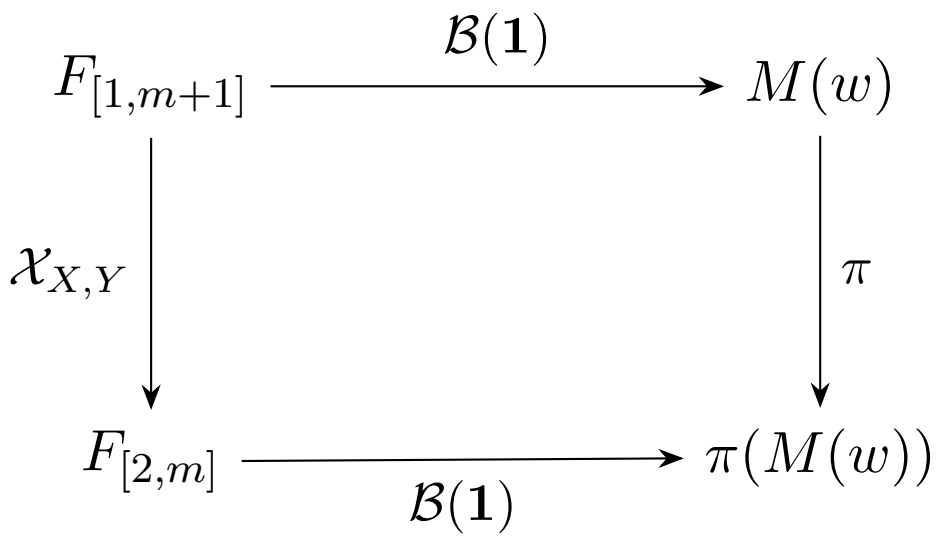

\subsection{A polynomial refinement and its inverse}
\begin{theorem}[Multivariable ancestor refinement]\label{thm:weighted}
Let $M$ be the boundary-state matrix of a path with at least two
vertices, and let $u,v$ be the weights of its old left and right
endpoints, which become internal vertices when the path is extended.
Then its four extended boundary-state matrices are
\begin{equation}\label{eq:weighted}
 N_{X,Y}=X\Delta_u M \Delta_vY,\qquad X,Y\in\{L,R\}.
\end{equation}
They satisfy $\det N_{X,Y}=uv\det M$ and
\[
 M=\Delta_u^{-1}X^{-1}N_{X,Y}Y^{-1}\Delta_v^{-1}.
\]
If $M$ is a path boundary matrix, the division in this inverse is exact
in the polynomial ring. The pair $(X,Y)$ is uniquely determined by
$N_{X,Y}(\mathbf1)$, via Theorem~\ref{thm:forest}.
For a singleton of weight $u$, the first refinement is
$N_{X,Y}=X\Delta_uY$ with determinant $u$.
\end{theorem}
\begin{proof}
Insert one edge at either end in \eqref{eq:transfer}.
The newly internal vertices contribute their diagonal factors.
Taking determinants and multiplying by the inverses gives the
identities; for a singleton there is just one newly internal vertex.
The assertion of polynomial recovery concerns the image of the
specified refinement, not arbitrary polynomial matrices with monomial
determinant.
\end{proof}

\begin{theorem}[Weighted diamond gluing]\label{thm:glue}
Let $M=\left(\begin{smallmatrix}a&b\\c&d\end{smallmatrix}\right)$
with $\mu=\det M$ and put
$V(t)=\left(\begin{smallmatrix}1&0\\1&t\\0&1\end{smallmatrix}\right)$.
The corner-preserving weighted array is
\[
 \mathcal T(M;u,v)=V(u)MV(v)^t=
 \begin{pmatrix}
 a&a+vb&b\\
 a+uc&a+vb+uc+uvd&b+ud\\
 c&c+vd&d
 \end{pmatrix}.
\]
Its four adjacent blocks in ordinary matrix order are
\[
 \begin{pmatrix}
 N_{L,R} & N_{L,L}\Delta_v^{-1}\\
 \Delta_u^{-1}N_{R,R}& \Delta_u^{-1}N_{R,L}\Delta_v^{-1}
 \end{pmatrix}_{\!\textnormal{cell}},
\]
where the notation lists the overlapping $2\times2$ blocks, not a
$4\times4$ matrix. Their determinants in the same order are
$uv\mu,u\mu,v\mu,\mu$. All blocks are polynomial, including the
ones expressed by Laurent diagonal factors.
\end{theorem}
\begin{proof}
The consecutive two-row submatrices of $V(u)$ are $L\Delta_u$ and
$\Delta_u^{-1}R\Delta_u$. Those of $V(v)$, after transposition, are
$\Delta_v R$ and $\Delta_v L\Delta_v^{-1}$. Multiplying on the left and right
gives precisely the four blocks and the claimed determinants.
For the singleton the formula applies with $M=E$ and $v=1$.
\end{proof}

\begin{example}[The path of $11/3$]\label{ex:eleven}
Consider $1\to2\to3\leftarrow4\to5$, the orientation of
\cite[Example 5.2]{KogisoInterval}. Its word is $LLRL$ and its boundary
matrix is
\[
 \mathcal B_{1,5}=\begin{pmatrix}
 1+y_4&y_4\\
 1+y_2+y_4+y_2y_4+y_2y_3y_4&y_4(1+y_2+y_2y_3)
 \end{pmatrix}.
\]
Its determinant is $y_2y_3y_4$, and its value at $\mathbf1$ is
$\left(\begin{smallmatrix}2&1\\5&3\end{smallmatrix}\right)$.
The sum of its entries is $11$; the sum of its first row is $3$.
These give the two unweighted counts for the rational $11/3$.
Deleting the left source and the right sink yields
\[
 D_1Z_5 F_{[1,5]}=1+y_2+y_4+y_2y_4+y_2y_3y_4,
 \qquad
 \mathcal B_{2,4}=\begin{pmatrix}1&1\\1&1+y_3\end{pmatrix}.
\]
The original boundary matrix is $L\Delta_{y_2}\mathcal B_{2,4}\Delta_{y_4}L$.
At $\mathbf1$ the four siblings, in top, left, right, bottom order, are
\[
 \begin{pmatrix}2&1\\5&3\end{pmatrix},\quad
 \begin{pmatrix}1&2\\2&5\end{pmatrix},\quad
 \begin{pmatrix}5&3\\3&2\end{pmatrix},\quad
 \begin{pmatrix}2&5\\1&3\end{pmatrix}.
\]
The parent word is $LR$ and its parent is the empty word.
\end{example}

\subsection{Global weighted grids}
The local formula admits a compatible iteration even though the
unscaled boundary matrices of different cells need not agree on a
common side.

\begin{theorem}[Rank-two refinement with monomial gauges]\label{thm:gaugegrid}
Fix a path boundary matrix $M$ and a depth $h$. Prescribe weights
$u_i,v_i$ for the vertices that become internal at the $i$th
extension on the left and right, shared by all choices at that
depth. If the initial path is a singleton, take $v_1=1$.
There exist polynomial $(2^h+1)\times2$ matrices $U_h,W_h$ such that
\[
 T_h=U_h M W_h^t
\]
has the following properties:
\begin{enumerate}
\item Each depth-$h$ boundary matrix is the corresponding adjacent
cell of $T_h$, multiplied on the left and right by diagonal
monomial matrices (depending on the cell).
\item The extreme rows of $U_h,W_h$ are the standard basis vectors.
For all row pairs $i<i'$ and column pairs $j<j'$,
\[
 \det (T_h)_{\{i,i'\},\{j,j'\}}
 =\det (U_h)_{\{i,i'\},:}\,\det M\,
   \det (W_h)_{\{j,j'\},:}.
\]
In particular $T_h$ has rank two over the fraction field, adjacent
minors are monomials, and all larger minors vanish.
\item At all weights one, $T_h=\mathcal T_h(M(\mathbf1))$ of
Theorem~\ref{thm:refine}.
\end{enumerate}
\end{theorem}
\begin{proof}
\emph{(1) Initialization.} Use the ordered pair $(e_1,e_2)$ of row vectors, with $e_1=(1,0)$ and $e_2=(0,1)$. Choose these vectors as representatives of the two extreme boundaries.

\emph{(2) Induction.} At stage $i$ replace each actual pair $(r,s)$ by $(r,r+u_i s)$ and $(r+u_i s,u_i s)$; these are the actions $L\Delta_{u_i}$ and $R\Delta_{u_i}$. Consecutive pairs share a vector up to a monomial at stage zero (there is only one pair). At an old boundary this remains true because an endpoint is retained up to a factor $1$ or $u_i$. A new boundary is shared exactly by its two new pairs. Retain the preceding representative at each old boundary and choose $r+u_i s$ at each new one. Thus each actual row is a monomial multiple of its polynomial representative. The list of representatives is $U_h$. The analogous construction with $v_i$ gives $W_h$ since $(\Delta_{v_i}Y)^t=Y^t\Delta_{v_i}$, with transpose interchanging $L,R$.

\emph{(3) Conclusion.} Combining row and column pairs proves (1) in the statement. Extreme rows are retained; hence both factors have full column rank. Taking determinants gives the minor identity. Adjacent actual cells have monomial determinant by Theorem~\ref{thm:weighted}; division by their monomial gauges yields monomials, since the representative cells are polynomial. At weights one every gauge is one and the construction is ordinary mediant insertion.
\end{proof}

\begin{example}[Depth two]
With row weights $u_1,u_2$, the first-stage representatives are $e_1,e_1+u_1e_2,e_2$. The actual pairs are $(e_1,e_1+u_1e_2)$ and $(e_1+u_1e_2,u_1e_2)$. The second-stage representative matrix is
\[
 U_2=\begin{pmatrix}
 1&0\\1+u_2&u_1u_2\\1&u_1\\1&u_1(1+u_2)\\0&1
 \end{pmatrix}.
\]
The ordered adjacent minors are $u_1u_2, u_1, u_1u_2,1$.
With $W_2$ given by replacing $u$ by $v$, the $5\times5$ grid is $U_2MW_2^t$. Its sixteen adjacent minors are the products of the respective two factors and $\det M$. At all weights one, both matrices are $V_2$.
\end{example}

\section{Optimal simultaneous realization in ASM threshold posets}
We now establish the ambient poset and extraction conventions independently of \cite{KogisoInterval}. Let
\[
 \begin{gathered}
 \Pi_n=\{(a,b,c,d)\in\Z_{\ge0}^4:a+b+c+d=n-2\},\\
 (a,b,c,d)\le(a',b',c',d')
 \iff a\ge a',\ b\le b',\ c\le c',\ d\ge d'.
 \end{gathered}
\]
This is the ASM threshold poset, in tetrahedral coordinates (cf. \cite{Striker}). Here and below $n\ge2$. Its downward covers transfer one unit from $b$ or $c$ to $a$ or $d$. The rank is $b+c$.

\begin{lemma}[Threshold coordinates and convex extraction]\label{lem:selfcontained}
Order ideals of $\Pi_n$ correspond bijectively to ASMs of order $n$. If $C$ is any order-convex subposet of a finite poset $P$, put $S_C=\downarrow C\setminus C$ and $T_C=P\setminus\downarrow C$. Then
\[
 D_{S_C}Z_{T_C}F_P=F_C,
 \qquad D_S=\prod_{s\in S}D_s,\quad Z_T=\prod_{t\in T}Z_t.
\]
\end{lemma}
\begin{proof}
An ASM corresponds to a monotone triangle $x_{ij}$ ($1\le j\le i\le n$) with bottom row $1,\ldots,n$, strictly increasing rows and interlacing
$x_{i+1,j}\le x_{ij}\le x_{i+1,j+1}$. Indeed the column partial sums of the first $i$ ASM rows are zero or one, and their $i$ occupied positions form row $i$ of the triangle. Row alternation is equivalent to the interlacing of successive lists; conversely the differences of successive indicator vectors recover the ASM. The triangle inequalities imply $j\le x_{ij}\le n-i+j$. Encode $x_{ij}\ge j+k$, $1\le k\le n-i$, by the vertex
\[
 (a,b,c,d)=(j-1,i-j,k-1,n-i-k).
\]
The four threshold implications are those to $(i,j,k-1)$, $(i-1,j,k)$, $(i+1,j+1,k-1)$ and $(i,j+1,k)$ whenever the target is an actual threshold. The first enforces nesting, the next two interlacing, and the fourth strict increase. They are precisely the four downward unit transfers of the displayed poset, and together are equivalent to the triangle inequalities (thresholds outside the range that arise in these implications are automatic or have no corresponding inequality). Thus ideals encode the triangles bijectively.

For the extraction statement, $\downarrow C$ is an ideal and $S_C$ is an ideal by convexity. The ideals $I$ of $P$ containing $S_C$ and disjoint from $T_C$ are exactly $S_C\cup J$ for $J\in\mathcal I(C)$. Indeed every predecessor of a point of $J$ belongs either to $S_C$ or to $J$. Differentiation selects the occupied variables in $S_C$ and removes their weights, and zero evaluation excludes $T_C$; multiaffineness gives the identity.
\end{proof}

Write $\mathcal A_n=F_{\Pi_n}$.

\begin{definition}[Compatible and separable embeddings]\label{def:separable}
For a fixed central word $w$ and depth $h$, consider the paths
$Q(uwv)$ with $|u|=|v|=k\le h$. A \emph{compatible family} in
$\Pi_n$ assigns an order-convex order embedding (injective and preserving and reflecting the order, hence oriented covers) to each
such word, retaining the embedded central subpath when the first
and last letters are deleted. A family is \emph{separable} if,
in addition, the ordered list of images of the left extension of a word $uwv$
(including its attachment to the central path) depends only on $u$,
and the ordered list of images of the right extension only on $v$. The embedded
central path is fixed throughout. This does not require the images
of different full paths to be disjoint.
We write $n_{\min}(w,h)$ for the least order allowing a compatible
family, and $n_{\min}^{\mathrm{sep}}(w,h)$ for the least order allowing
a separable one.
\end{definition}

\begin{theorem}[Common finite-depth ASM realization]\label{thm:asm}
Fix a word $w$ of length $m\ge0$ and a depth $h\ge0$.
Let $p_t,r_t$ count $L,R$ in the first $t$ letters of $w$, and put
\[
 \kappa(w)=\min\left\{p_m+\max_t(r_t-p_t),\ 
 r_m+\max_t(p_t-r_t)\right\},
 \qquad \eta_h(w)=\max\{p_m,r_m,\kappa(w)-h\}.
\]
All descendants of $w$ of depths at most $h$ admit a separable
family of convex path embeddings in a common $\Pi_n$ for
\[
 n\ge \eta_h(w)+3h+2.
\]
They may be chosen so that each child extends the embedded path of its
parent by one threshold vertex at either end, with all central
vertices unchanged. For each non-singleton path its boundary matrix
entries are extractions of $\mathcal A_n$ with prescribed endpoint
states in addition to the conditions isolating that path.
At weights one each entry counts ASMs with the corresponding
threshold conditions, and the resulting matrix has determinant one.
\end{theorem}
\begin{proof}
Write $p=p_m,r=r_m$, $s=\max_{0\le t\le m}(r_t-p_t)$, and $B_0=\max(h,h+r-p,s)$.
Place the central vertices at
\[
 z_t=(h+r_t,\ B_0+p_t-r_t,\ 0,\ h+p-p_t),
 \qquad 0\le t\le m.
\]
Their coordinate sum is $2h+p+B_0=3h+\max(p,r,p+s-h)$.
The second coordinate is nonnegative along the central path and at least $h$ at both ends. The first coordinate at the left end and the fourth at the right end are $h$; these are the only other coordinates that can decrease under outward extensions. For larger $n$ add the required constant to the second coordinate. In the slice $c=0$, moving from left to right, use
the two displacement vectors
\[
 e_L=(0,1,0,-1),\qquad e_R=(1,-1,0,0).
\]
These give the intended increasing and decreasing cover relations.
Extend at the left by subtracting the indicated displacement and
at the right by adding it, for each ancestor step. Up to $h$
extensions on either side no coordinate is negative, because along
either extension each coordinate changes by at most one per step.
All original vertices remain fixed. In this construction the
left and right images depend on their respective words only,
so the family is separable.
For any segment with mixed letters, its endpoints have strictly
increasing $a$ and strictly decreasing $d$ and are incomparable.
For a segment of a single letter, the two fixed coordinates force
the entire order interval in $\Pi_n$ to be exactly the intermediate
vertices of the segment. Different positions in any one path
are distinct since the total increase of $a-d$ is the number of
steps. The paths are therefore induced and order-convex.
This gives the bound $3h+2+\max(p,r,p+s-h)$.
The coordinate permutation $(a,b,c,d)\mapsto(b,a,d,c)$ is
order-reversing. Apply the same construction with $L,R$
interchanged and compose with this permutation to get the
other bound $3h+2+\max(p,r,r+\max_t(p_t-r_t)-h)$. Taking their minimum gives $3h+2+\eta_h(w)$. For example, $w=RRLLLLRR$ has $p=r=4$, $\kappa(w)=6$ and $\eta_1(w)=5$, so depth one is realized in order $10$.

For each embedded path $C$, Lemma~\ref{lem:selfcontained} gives
$D_{S_C}Z_{T_C}\mathcal A_n=F_C$. Applying the endpoint $D$ or $Z$ operators
yields its four boundary entries, with the endpoint weights removed.
At $\mathbf1$ these are counts of the stipulated threshold events.
The determinant follows from \eqref{eq:transfer}.
\end{proof}
\begin{remark}
The bound here concerns separable embeddings of an entire finite
subtree, not the least ASM order for an individual word. Distinct
paths may meet away from their shared parent; no disjointness or
injective embedding of the entire tree as a graph is asserted.
The extraction sets outside a path can change between children.
A single compatible system of conditioning events and exact
polynomial gluing inside $\mathcal A_n$ is a further problem.
For a singleton the interval polynomial counts the two possible
occupations; its transfer identity does not represent four
independent endpoint counts.
\end{remark}

\subsection{Optimal orders at the identity root}
\begin{lemma}[Convex chains in the tetrahedral poset]\label{lem:chaintransfer}
Let $z_0>z_1>\cdots>z_k$ be a saturated, order-convex chain in
$\Pi_n$, where $k\ge1$. All $k$ downward steps transfer one unit
from the same coordinate in $\{b,c\}$ to the same coordinate in
$\{a,d\}$.
\end{lemma}
\begin{proof}
Write $z_0=(a,b,c,d)$ and $z_k=(a',b',c',d')$.
The total decreases of $b,c$ and the total increases of $a,d$ are
both $k$. A first downward step from $z_0$ towards $z_k$ can transfer
one unit from any coordinate with a positive prescribed decrease
to any coordinate with a positive prescribed increase. Each such
transfer gives a distinct cover of $z_0$ in the order interval
between the endpoints: the coordinates remain nonnegative and the
coordinate inequalities towards $z_k$ hold. If either the set of
decreasing coordinates or the set of increasing coordinates has
more than one element, this interval has at least two such covers
and cannot be a chain. Thus there is a unique pair of coordinates
with nonzero changes. Monotonicity of each coordinate along a
downward chain forces every step to use this same pair.
\end{proof}

\begin{theorem}[Sharp separable ASM embedding bound for the identity root]
\label{thm:sharpasm}
For the empty word $\varnothing$, corresponding to $E$, the least ASM
order admitting a separable convex embedding of the complete
depth-$h$ ancestor subtree is
\[
 \boxed{n_{\min}^{\mathrm{sep}}(\varnothing,h)=3h+2}
 \qquad(h\ge0).
\]
Moreover, if $h>0$ and the order is minimal, the image of the root
has exactly three coordinates equal to $h$ and the remaining
coordinate equal to zero. The two transfer types on the pure
all-$L$ and all-$R$ paths share precisely one coordinate.
\end{theorem}
\begin{proof}
The case $h=0$ follows from the singleton in $\Pi_2$.
For the upper bound when $h\ge1$, the construction of
Theorem~\ref{thm:asm} with $w=\varnothing$ has central vertex
$(h,h,0,h)$ in $\Pi_{3h+2}$. A left extension depends only on its
left word, and a right extension only on its right word, so it
is separable.

For the lower bound consider the paths of words $L^{2h}$
and $R^{2h}$ in any separable family. Each is a convex chain
with $2h$ edges and with the common root vertex $z$ at its
centre. Read both chains in their downward direction. By
Lemma~\ref{lem:chaintransfer}, each uses a single transfer type,
say $\tau_L$ and $\tau_R$, respectively. A transfer type consists
of a donor from $\{b,c\}$ and a recipient from $\{a,d\}$.
There are $h$ downward steps from $z$ and $h$ upward steps from
$z$ along each chain. Hence the donor and recipient coordinates
of each type are both at least $h$ at $z$.

The two types must be different. Indeed, in the mixed word
$L^hR^h$, the left half is the same embedded half-path as in
$L^{2h}$, and the right half is the same embedded half-path as in
$R^{2h}$, by separability. Both go down from the common central
vertex $z$. If the transfer types were equal, the two neighbours
of $z$ in this mixed path would coincide, contradicting
injectivity of that path embedding.

The union of two different donor--recipient pairs contains at
least three distinct coordinates. Therefore $n-2$, the sum of
all coordinates of $z$, is at least $3h$.
If equality holds, the two pairs have precisely one coordinate
in common (otherwise four coordinates would be at least $h$),
the three involved coordinates are exactly $h$, and the fourth
is zero. This proves both assertions.
\end{proof}

\begin{theorem}[Sharp unrestricted minimum for the identity root]\label{thm:nonsep}
For compatible families, with no separability condition,
\[
 n_{\min}(\varnothing,h)=
 \begin{cases}2&h=0,\\4&h=1,\\3h+2&h\ge2.\end{cases}
\]
\end{theorem}
\begin{proof}
The upper bound $3h+2$ comes from Theorem~\ref{thm:sharpasm}; depth zero is immediate and depth one is proved by Example~\ref{ex:weak}. Suppose $h\ge2$ and a compatible family exists with $n-2<3h$. Its pure word $L^{2h}$ is a convex chain, so by Lemma~\ref{lem:chaintransfer} one donor and one recipient coordinate of the central vertex $z$ are at least $h$. Interchanging $a,d$ and $b,c$ if needed, assume $a,b\ge h$. Then $c,d<h$.

The path for $LR$ has two distinct lower covers of $z$. Extend it to $L^h R^h$. Each half of the latter path is a convex chain of length $h$ going down from $z$. The initial transfers are fixed by parent--child compatibility and, by Lemma~\ref{lem:chaintransfer}, each repeats throughout its half. Since only $b$ can supply $h$ units downward, the two initial transfers must be $b\to a$ and $b\to d$.

Now consider the half that begins with $b\to a$. Extend this half in the opposite order direction for $h-1$ edges (and extend the other half arbitrarily at each stage). Such a descendant belongs to the family, and the original three vertices are retained. The first upward step cannot transfer $a\to b$ or $a\to c$: in either case the resulting vertex would be greater than or equal to the retained lower neighbour $z+e_d-e_b$ on the other side. But the unique intervening subpath has both upward and downward edges, so those vertices must be incomparable. Here $e_i$ denotes the coordinate unit vector. Consequently the first upward transfer must use $d$, and by chain rigidity every step of the upward run does so. At its start (the vertex $z+e_a-e_b$) that coordinate still equals $d$, hence $d\ge h-1$.

Dually, the $RL$ path has two distinct upper covers of $z$. Extend it to $R^hL^h$; because only $a$ can supply $h$ units upward, its two initial transfers are $a\to b$ and $a\to c$. Continuing the branch beginning with $a\to b$ by a downward run of length $h-1$ forces the donor $c$: a first step using $b$ would make the resulting vertex comparable to the retained other upper neighbour, contradicting order reflection. Thus $c\ge h-1$.

We obtain $n-2=a+b+c+d\ge 2h+2(h-1)\ge3h$, a contradiction. This uses only preservation of the parent path, not independence of the two halves.
\end{proof}

\begin{figure}[ht]
\centering
\begin{tikzpicture}[>=Stealth, scale=.95, every node/.style={font=\small}]
\node[draw,rounded corners,fill=blue!7] (z) at (0,0) {$(1,1,0,1)$};
\node[draw,rounded corners] (ll) at (-3, -1.25) {$(1,0,0,2)$};
\node[draw,rounded corners] (lr) at (-3, 1.25) {$(0,2,0,1)$};
\node[draw,rounded corners] (rl) at (3, 1.25) {$(1,2,0,0)$};
\node[draw,rounded corners] (rr) at (3,-1.25) {$(2,0,0,1)$};
\draw[->] (ll)--node[below left] {$L$}(z);
\draw[->] (z)--node[above left] {$R$}(lr);
\draw[->] (z)--node[above right] {$L$}(rl);
\draw[->] (rr)--node[below right] {$R$}(z);
\node[font=\footnotesize] at (-3,2) {left choices};
\node[font=\footnotesize] at (3,2) {right choices};
\end{tikzpicture}
\caption{Separable depth-one embedding in $\Pi_5$. Choose one
left vertex and one right vertex independently, through the
common root. Arrows indicate increasing order.}
\label{fig:separable}
\end{figure}
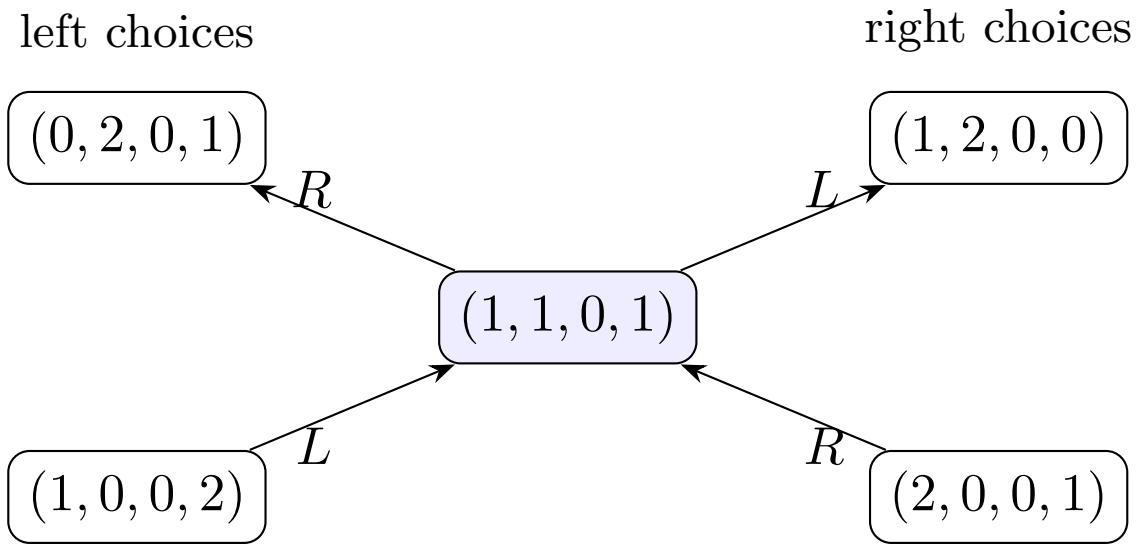

\begin{example}[A nonseparable family of depth one]\label{ex:weak}
For $h=1$, the weaker common-embedding problem for the empty
word has minimum $4$, whereas the separable minimum is $5$.
To see this, in $\Pi_4$ take
\[
 z=(1,1,0,0),\quad
 \ell_1=(2,0,0,0),\quad \ell_2=(1,0,0,1),\quad
 u_1=(0,2,0,0),\quad u_2=(0,1,1,0).
\]
The four paths for the words $LL,LR,RL,RR$ can be chosen,
in left-to-right order, as
\[
 (\ell_1,z,u_1),\quad (\ell_1,z,\ell_2),\quad
 (u_1,z,u_2),\quad (u_1,z,\ell_1).
\]
The chain interval $[\ell_1,u_1]$ consists of exactly its three
displayed vertices. The $\ell_i$ are incomparable lower covers
of $z$ and the $u_i$ are incomparable upper covers of $z$.
Thus all four paths are induced and order-convex and have the
same central root. The first path already has two edges, so the
rank bound $n-2\ge2$ gives minimality. The right half of $RR$
differs from the right half of $LR$, and the family is not
separable. By contrast the separable construction at order
$5$ is illustrated in Figure~\ref{fig:separable}.
\end{example}

\paragraph{Finite check.}
An independent finite test is available directly from the definition. For an embedded path $P$ and remaining depth $k$, return true for $k=0$. Otherwise for each of the four pairs of outer letters, enumerate the covers of its two endpoints in the specified directions, retain the extended paths which are injective, reflect the prescribed comparisons and contain every interval between comparable vertices, and recursively test them at depth $k-1$. Return true precisely when each of the four pairs has at least one successful extension. Test every possible central vertex in $\Pi_n$. This recursion is exact for compatible families (not for separable ones), since the four subtrees can be chosen independently once the parent is fixed. Checking $n$ and $n-1$ at the claimed optimum suffices because adding the same unit to every vertex in a fixed coordinate preserves all comparisons and intervals. The checks at depths one through four agree with Theorem~\ref{thm:nonsep}. The separable values in Table~\ref{tab:identity} are those of Theorem~\ref{thm:sharpasm}.

\begin{table}[ht]
\centering
\begin{tabular}{lrrrrr}
\toprule
$h$ &0&1&2&3&4\\
\midrule
$n_{\min}(\varnothing,h)$&2&4&8&11&14\\
$n_{\min}^{\mathrm{sep}}(\varnothing,h)$&2&5&8&11&14\\
\bottomrule
\end{tabular}
\medskip
\caption{Exact minima at the identity root. The unrestricted and separable problems differ only at depth one. The unrestricted values for $1\le h\le4$ were also checked by finite search.}
\label{tab:identity}
\end{table}

\subsection{Sharp bounds for nonempty central words}
\begin{theorem}[Long constant central words]\label{thm:constant}
If $w=L^m$ or $R^m$ with $m>h\ge0$, then
\[
 n_{\min}(w,h)=n_{\min}^{\mathrm{sep}}(w,h)=m+2h+2.
\]
\end{theorem}
\begin{proof}
By order duality it suffices to take $w=L^m$. The all-$L$ descendant is a chain of $m+2h$ edges, so the ambient rank $n-2$ is at least $m+2h$.
In $\Pi_{m+2h+2}$ put the central path at
\[
 z_t=(m+h-t,h+t,0,0),\quad 0\le t\le m.
\]
Reading outward on the left, if $l,r$ count the letters $L,R$ added so far, use $(m+h+l-r,h-l,r,0)$.
Reading outward on the right, if $l',r'$ count $L,R$, use $(h-l',h+m+l'-r',0,r')$.
All coordinates are nonnegative, and the sum is $m+2h$. These prescriptions extend the path by one cover per side and depend on the corresponding word alone.

Within the left extension, a mixed segment has decreasing $b$ and increasing $c$, so its endpoints are incomparable; on the right a mixed segment has decreasing $a$ and increasing $d$ and is likewise incomparable. A pure segment on either side uses a single transfer type. A left vertex with $r>0$ cannot be below any central vertex; it can be above a central vertex only if $l=0$ and the central vertex is $z_0$, exactly the pure $R$ case. For $r=0$ the left vertex lies on the continuation of the central chain. The corresponding right assertions follow by reversing the path and order (swapping $a,b$ and $c,d$). For a vertex on each extension, the left $a$ coordinate is at least $m>h$, whereas the right $a$ coordinate is at most $h$. Thus the right vertex cannot be below the left. The left can be below the right only if $r=r'=0$ (by the $c,d$ inequalities), precisely the all-$L$ segment. In that case both extensions and the central path use the same transfer type. The comparisons also show injectivity. Each comparable pair therefore has its entire ambient interval on the path, because a single transfer type determines a chain interval. This proves convexity and compatibility.
\end{proof}

\begin{theorem}[Short constant central words]\label{thm:short-constant}
If $w=L^m$ or $w=R^m$ with $1\le m\le h$, then
\[
  n_{\min}(w,h)=n_{\min}^{\mathrm{sep}}(w,h)=m+3h+2 .
\]
\end{theorem}

\begin{proof}
The order-reversing coordinate permutation $(a,b,c,d)\mapsto(b,a,d,c)$
interchanges the letters $L$ and $R$, so it suffices to take $w=L^m$.
Here $p_m=m$, $r_m=0$ and $\kappa(w)=m$, whence $\eta_h(w)=m$.
Theorem~\ref{thm:asm} therefore provides a separable family in
$\Pi_{m+3h+2}$. Since every separable family is compatible,
\[
  n_{\min}(w,h)\le n_{\min}^{\mathrm{sep}}(w,h)\le m+3h+2 ,
\]
and it remains to prove that $n_{\min}(w,h)\ge m+3h+2$.

Suppose that a compatible family exists in $\Pi_n$ with $n-2<m+3h$. Let
$z_0<z_1<\cdots<z_m$ be the embedded central path, and write
$z_0=(a,b,c,d)$. The descendant $L^hL^mL^h$ is embedded as a convex chain
with $m+2h$ edges. By Lemma~\ref{lem:chaintransfer}, all its upward steps
transfer one unit from the same coordinate in $\{a,d\}$ to the same
coordinate in $\{b,c\}$. The interchanges $a\leftrightarrow d$ and
$b\leftrightarrow c$ are automorphisms of $\Pi_n$, so we may assume that
these steps are of type $a\to b$. In particular
\[
  z_t=(a-t,\,b+t,\,c,\,d)\qquad(0\le t\le m).
\]
The chain has $m+h$ edges above $z_0$ and $h$ edges below it. Hence
$a\ge m+h$ and $b\ge h$. As $a+b+c+d=n-2<m+3h$, we obtain $c+d<h$, and in
particular $c<h$ and $d<h$.

Now consider the descendant $R^hL^mR^h$, with embedded vertices, from left to
right,
\[
  x_h,\dots,x_1,\;z_0,\dots,z_m,\;y_1,\dots,y_h .
\]
The central vertices are the same as before, by compatibility. The
orientation of the letter $R$ gives
\[
  z_0<x_1<\cdots<x_h,\qquad z_m>y_1>\cdots>y_h ,
\]
and both are saturated convex chains. We determine their transfer types by
Lemma~\ref{lem:chaintransfer}.

\emph{The left chain.} Its $h$ upward steps all take one unit from the same
coordinate, which is $a$ or $d$ and has value at least $h$ at $z_0$. Since
$d<h$, this coordinate is $a$. The receiving coordinate is not $b$, since
otherwise $x_1=z_1$, contradicting injectivity (recall that $m\ge1$). Hence
the type is $a\to c$, and
\[
  x_h=(a-h,\;b,\;c+h,\;d).
\]

\emph{The right chain.} Its $h$ downward steps all take one unit from the same
coordinate, which is $b$ or $c$ and has value at least $h$ at
$z_m=(a-m,b+m,c,d)$. Since $c<h$, this coordinate is $b$. The receiving
coordinate is not $a$, since otherwise $y_1=z_{m-1}$, again contradicting
injectivity. Hence the type is $b\to d$, and
\[
  y_h=(a-m,\;b+m-h,\;c,\;d+h).
\]

Because $m\le h$, we have
\[
  a-m\ge a-h,\qquad b+m-h\le b,\qquad c\le c+h,\qquad d+h\ge d ,
\]
that is, $y_h\le x_h$ in $\Pi_n$. On the other hand, the segment of the path
from $x_h$ to $y_h$ contains both letters, so these two vertices are
incomparable in $Q(R^hL^mR^h)$. This contradicts the fact that the embedding
reflects the order. Therefore $n-2\ge m+3h$.
\end{proof}

\begin{corollary}[Constant central words]\label{cor:constant-words}
Let $m\ge1$, $h\ge0$ and $w\in\{L^m,R^m\}$. Then
\[
  n_{\min}(w,h)=n_{\min}^{\mathrm{sep}}(w,h)=
  \begin{cases}
    m+3h+2, & 1\le m\le h,\\[2pt]
    m+2h+2, & m>h .
  \end{cases}
\]
\end{corollary}

\begin{proof}
Combine Theorems~\ref{thm:constant} and~\ref{thm:short-constant}.
\end{proof}

\begin{remark}\label{rem:constant-transition}
The hypothesis $m>h$ in Theorem~\ref{thm:constant} cannot be weakened
when $h\ge1$. The minimum equals $4h+2$ at $m=h$ and $3h+3$ at $m=h+1$, so for
$h\ge2$ it is not monotone in the length of the central word. The proof of
Theorem~\ref{thm:short-constant} explains the transition. The transfer types
$a\to c$ on the left and $b\to d$ on the right are exactly those used in
Theorem~\ref{thm:constant}; the outer endpoints of $R^hL^mR^h$ are then
incomparable precisely when $m>h$. For $w=\varnothing$ and $h\ge2$, the
formula $m+3h+2$ remains valid at $m=0$, by
Theorem~\ref{thm:nonsep}.
\end{remark}

\begin{example}[A sharp mixed-word example at depth one]
For $w=LLRR$, take the central path in $\Pi_5$ to be
\[
 (0,0,1,2),\ (0,0,2,1),\ (0,0,3,0),\ (1,0,2,0),\ (2,0,1,0).
\]
The independent endpoint choices are
\[
\begin{array}{c|cc}
 & L & R\\\hline
\text{left}&(0,0,0,3)&(0,1,1,1)\\
\text{right}&(1,1,1,0)&(3,0,0,0).
\end{array}
\]
Each of the four paths has exactly the comparisons prescribed by its pure-letter segments, as direct coordinate inequalities show. Each such segment uses just one transfer type, giving convexity. The descendant $LLLRRR$ contains a three-edge chain, hence $n\ge5$. This proves
\[
 n_{\min}(LLRR,1)=n_{\min}^{\mathrm{sep}}(LLRR,1)=5,
\]
whereas Theorem~\ref{thm:asm} gives the upper bound $7$. Similarly, for $LL$ at depth one Theorem~\ref{thm:constant} gives the exact value $6$, while the bound of Theorem~\ref{thm:asm} is $7$. Both optimal realizations use the fourth coordinate for some extensions.
\end{example}

\section{The commutator subgroup and the positive intersection}\label{sec:modular}
Set $H=\langle A,B\rangle$ (group generation), $K=H\cap G^+$, and $P=\mon{A,B}$, where monoid generation includes the identity.
\begin{proposition}[Classical modular-group facts]\label{prop:group}
One has
\[
 H=[G,G]\cong F_2,\qquad G/H\cong\Z/12\Z.
\]
The elements $A,B$ are a free basis of $H$, which is a torsion-free normal congruence subgroup of exact level $12$.
\end{proposition}
\begin{proof}
Put $C=LR$. Direct calculation gives $B=AC^{-1}A$ and $C=AB^{-1}A$. Let
$S=\left(\begin{smallmatrix}0&-1\\1&0\end{smallmatrix}\right)$ and use bars for the images in $\PSL_2(\Z)=\langle s,t\mid s^2=t^3=1\rangle$, with $s=\bar S$, $t=\overline{SR}$. Then $\bar R=st$, $\bar L=st^{-1}$, and $\bar A=[s,t]$, $\bar C=[s,t^{-1}]$, with $[x,y]=xyx^{-1}y^{-1}$.
The subgroup generated by $\bar A,\bar C$ is normal: conjugation by $s$ inverts each generator, while
$t\bar A t^{-1}=\bar A^{-1}\bar C$ and $t\bar C t^{-1}=\bar A^{-1}$.
Its quotient is abelian, so it is the commutator subgroup. The abelianization of $C_2*C_3$ has order six. The kernel meets no conjugate of either factor nontrivially; the free-product tree thus gives a free group of rank two (its Euler characteristic is $6(1/2+1/3-1)=-1$).

For $G$, the presentation $S^4=1$, $S^2=(SR)^3$ gives the abelianization homomorphism
\[
 \eps:G\longrightarrow\Z/12\Z,
 \qquad \eps(R)=1,\quad\eps(L)=-1,\quad\eps(-E)=6.
\]
The subgroup $H$ lies in $\ker\eps$, and the projection onto $\PSL_2(\Z)$ is injective on that kernel. Since the image of $H$ is the entire projective commutator subgroup, $H=\ker\eps$. A generating pair of a rank-two free group is a free basis. For the classical congruence assertion see \cite[Exercise 8.5, p. 227]{MasonTuite}; for completeness it can be checked entirely in the finite quotient modulo $12$. The images of $A,B$ generate a group of size $96$, and those of $R,L$ generate a group of size $1152$. Here is a reproducible finite enumeration, using ordinary matrix multiplication modulo $12$: start with $C_0=\{E\}$ and set
\[
 C_{j+1}=C_j\cup\{cg:c\in C_j,\ g\in\mathcal G\}.
\]
Stop at the first equality $C_{j+1}=C_j$. For $\mathcal G=\{A,B\}$ and $\{R,L\}$ respectively the successive cardinalities, ending at stabilization, are
\[
\begin{split}
 &1,3,7,14,25,42,62,78,88,94,96;\\
 &1,3,7,15,31,63,127,243,419,635,839,997,1092,1134,1150,1152.
\end{split}
\] Finite closure under the generators also gives their inverses, so the index is $12$. Since $H$ already has index $12$, its preimage from the finite quotient equals $H$. If $\Gamma(N)\subseteq H$, then $R^N\in H$, so $12\mid N$.
\end{proof}
The projective image of $H$ defines the modular once-punctured torus. This is the classical geometric context of Cohn's Markov matrices \cite{Cohn,Aigner}.

\begin{definition}
For a word $w$, set $D(w)=\#R(w)-\#L(w)$.
\end{definition}
\begin{theorem}\label{thm:membership}
The positive intersection and Cohn monoid satisfy
\[
 K=\{M(w):D(w)\equiv0\pmod{12}\},\qquad P\subsetneq K\subsetneq G^+.
\]
In particular, membership in $K$ is decided by a finite cyclic automaton, with a step $+1$ for $R$ and $-1$ for $L$.
\end{theorem}
\begin{proof}
The congruence is Proposition~\ref{prop:group}. Both $A$ and $B$ have degree zero, whereas $LR\in K\setminus P$ and $R\notin K$. The automaton is simply addition in $\Z/12\Z$.
\end{proof}
For a word beginning in $R$ and ending in $L$, write
$w=R^{a_1}L^{a_2}\cdots R^{a_{2r-1}}L^{a_{2r}}$ with all $a_i>0$.
Its first column has ratio $[a_1,\ldots,a_{2r}]$, with the usual regular continued-fraction convention. The condition for $K$ is $\sum_i(-1)^{i-1}a_i\equiv0\pmod{12}$. This is a condition on the matrix representative, not on the rational number alone: $MR^j$ has the same first column but degree $D(w)+j$.
\begin{example}
The word $R^2LR^2LRL$ evaluates to
$\left(\begin{smallmatrix}30&19\\11&7\end{smallmatrix}\right)$; the word $RL^2R^4L$ evaluates to
$\left(\begin{smallmatrix}16&13\\11&9\end{smallmatrix}\right)$. Both have degree two. Appending $R^{10}$ puts either matrix in $K$ without changing its first column.
\end{example}

\section{Return words and the coloured forest}
\subsection{Colour counts}
Give a vertex $M(w)$ the colour $D(w)$ modulo $12$. On the four children $LML,LMR,RML,RMR$, the increments are $-2,0,0,2$.
Consequently $K$ lies entirely in the identity tree, and its membership need not be preserved by taking ancestors. For example
$AB\to LRRL\to RR\to E$ is an ancestor chain leaving $K$.

\begin{theorem}[Exact level counts]\label{thm:counts}
The number of vertices in $K$ at depth $k$ in the identity tree is $K_0=1$ and, for $k\ge1$,
\[
 K_k=\sum_{\substack{0\le j\le 2k\\j\equiv k\ (\mathrm{mod}\ 6)}}\binom{2k}{j}
 =\frac{4^k+2\cdot3^k+2}{6}.
\]
In particular $K_k/4^k\to1/6$.
\end{theorem}
\begin{proof}
A word of length $2k$ with $j$ occurrences of $R$ has degree $2j-2k$. With $\zeta=\exp(2\pi i/6)$, the roots-of-unity filter gives
\[
 K_k=\frac16\sum_{r=0}^5\zeta^{-kr}(1+\zeta^r)^{2k}
 =\frac16\sum_{r=0}^5(2\cos(\pi r/6))^{2k}.
\]
The squared eigenvalues are $4,3,1,0,1,3$; this proves the formula and limit.
\end{proof}
More generally, let $N_k(c)$ count degree $2c$ modulo $12$ at depth $k$. On the cyclic group $\Z/6\Z$ one has
\[
 N_{k+1}(c)=N_k(c-1)+2N_k(c)+N_k(c+1),\qquad
 N_0(c)=\mathbf1_{c=0}.
\]
Thus refinement acts on colours by convolution, and for all $k\ge1$,
\[
 N_k(c)=\frac{4^k+2\,3^k\cos(\pi c/3)+2\cos(2\pi c/3)}6.
\]
This follows by diagonalizing the convolution operator on the six characters. The same transition law applies to the odd-length trees after shifting their root colours.

\subsection{First returns}
\begin{definition}
A nonempty word of degree zero modulo $12$ is a \emph{first-return word} if every nonempty proper prefix has nonzero degree modulo $12$. Let $\mathcal R_0$ denote this set.
\end{definition}
\begin{theorem}[Free generators and first-return series]\label{thm:returns}
The monoid $K$ is free on $\mathcal R_0$, a countably infinite set. With $z$ marking half the word length, the series for the first-return generators is
\[
 U(z)=\sum_{w\in\mathcal R_0}z^{|w|/2}
 =\frac{2z(1-5z+5z^2)}{(1-2z)(1-4z+z^2)}.
\]
More explicitly, for $k\ge1$ the number $u_k$ of free generators of word length $2k$ is
\[
 u_k=\frac{(2+\sqrt3)^{k-2}+(2-\sqrt3)^{k-2}+2^k}{3}.
\]
In particular its initial coefficients are $2,2,4,10,28,86,284,986$.
\end{theorem}
\begin{proof}
Cut a zero-degree word at each successive return of its cumulative degree to zero in $\Z/12\Z$. The cuts give a factorization into first returns, and any such factorization must use exactly these cuts. The words $R(RL)^jL$, $j\ge0$, show that the alphabet is infinite. Every return word has even length. Thus if $K(z)=\sum_{k\ge0}K_kz^k$ counts words in $K$ of length $2k$, the free factorization gives $K(z)=1/(1-U(z))$. Theorem~\ref{thm:counts} gives
\[
 K(z)=\frac{(1-2z)(1-4z+z^2)}{(1-z)(1-3z)(1-4z)}.
\]
Solving for $U(z)$ gives the displayed rational function. Put $\lambda_\pm=2\pm\sqrt3$. The partial fraction expansion is
\[
 U(z)=-5+\frac{1}{3(1-2z)}
       +\frac{\lambda_+^{-2}}{3(1-\lambda_+z)}
       +\frac{\lambda_-^{-2}}{3(1-\lambda_-z)}.
\]
Taking coefficients of $z^k$ for $k\ge1$ gives the explicit formula.
\end{proof}
Note that $A,B,R^{12},L^{12}\in\mathcal R_0$. The monoid rank of $K$ is infinite although the ambient group $H$ has rank two. The growth constant in depth for the first-return alphabet is $2+\sqrt3<4$, so $u_k/K_k\to0$.

\begin{theorem}[Connected components of the zero-coloured forest]\label{thm:components}
The subgraph induced by $K$ on the ancestor forest is a disjoint union of full rooted binary trees. The component containing $E$ has precisely $2^k$ vertices at depth $k$, namely the words
\[
 X_k\cdots X_1\overline X_1\cdots\overline X_k,
 \qquad \overline L=R,\quad \overline R=L.
\]
Here the overline denotes letter exchange, not projective image. The number $b_k$ of component roots at depth $k$ is
\[
 b_0=1,\qquad b_1=0,\qquad
 b_k=\frac{4^{k-1}+3^{k-1}-1}{3}\quad(k\ge2).
\]
\end{theorem}
\begin{proof}
A zero-coloured parent has exactly two zero-coloured children, $LMR$ and $RML$. The unique-parent property shows that every component is a binary tree whose root has no zero-coloured parent. From $E$ these two choices enforce opposite outer letters at each step, which gives exactly the displayed words. At depth $k\ge1$ there are $2K_{k-1}$ vertices with a zero-coloured parent; hence $b_k=K_k-2K_{k-1}$. Substituting the formula in Theorem~\ref{thm:counts} proves the result.
\end{proof}
\begin{corollary}
The zero-coloured component of $E$ is exactly the set of symmetric matrices in $G^+$, and the fraction of zero-coloured vertices belonging to this component tends to zero.
\end{corollary}
\begin{proof}
Transpose interchanges $R$ and $L$ and reverses the word. By Lemma~\ref{lem:free}, symmetry is equivalent to the displayed reverse-complement form. No nonempty odd-length word has that form. The ratio is $2^k/K_k\to0$.
\end{proof}

\section{Cohn and Christoffel vertices}
\begin{definition}
We call a vertex \emph{Cohn type} if it belongs to $P$. We call it \emph{Markov type} if it is the matrix of a lower Christoffel word on the alphabet $A,B$, including the one-letter endpoints but not the empty word. The lower convention uses $A$ for a horizontal step and $B$ for a vertical step, of a primitive lattice segment in the first quadrant.
\end{definition}
The distinction is important: the Cohn alphabet $A,B$ is a free group basis, but most positive products in these letters are not Christoffel representatives. For example $\tr(A^2)=7$.

\begin{proposition}[Classical trace relation]\label{prop:trace}
If $(U,V)$ is a free basis of $H$ then $X=\tr U,Y=\tr V,Z=\tr(UV)$ satisfy
\[
 X^2+Y^2+Z^2=XYZ.
\]
Starting with $(A,B)$ yields the triple $(X,Y,Z)=(3,6,15)$. For the positive Nielsen substitutions $(U,V)\mapsto(U,UV)$ and $(UV,V)$, the rescaled traces satisfy the Markov mutation.
\end{proposition}
\begin{proof}
One calculates
$[A,B]=\left(\begin{smallmatrix}11&-24\\6&-13\end{smallmatrix}\right)$, of trace $-2$.
The commutator of a free basis is conjugate to this element or its inverse, since elementary Nielsen transformations generate the automorphisms of a free group. Fricke's identity
$\tr[U,V]=X^2+Y^2+Z^2-XYZ-2$ gives the equation.
For $x=X/3$, $y=Y/3$, $z=Z/3$ the equation is $x^2+y^2+z^2=3xyz$.
The trace identity $\tr(U^2V)=\tr U\tr(UV)-\tr V$ gives the replacement $y\mapsto3xz-y$; the other move follows in the same way.
\end{proof}
Classical standard factorization of Christoffel words identifies the proper words with the products in the positive Nielsen tree (see \cite{Reut}). In particular their traces divided by three are Markov numbers. This is a statement about distinguished representatives, not a claim that every group element or even every Cohn word produces a Markov number.

\begin{proposition}[Classical Cohn trace formula; cf. \cite{Reut}]
For a lower Christoffel word containing both letters, let $M=M(w)$. Then
$\tr M=3M_{12}$. Writing $M=\left(\begin{smallmatrix}p&m\\q&r\end{smallmatrix}\right)$, one has
$p^2+1=m(3p-q)$ and therefore $p^2\equiv-1\pmod m$.
\end{proposition}
\begin{proof}
Such a word is $AuB$, where the central word $u$ is a palindrome. Since $A$ and $B$ are symmetric, $M(u)=\left(\begin{smallmatrix}a&b\\b&c\end{smallmatrix}\right)$.
Multiplication gives
\[
 AM(u)B=\begin{pmatrix}
 10a+9b+2c&4a+4b+c\\
 5a+7b+2c&2a+3b+c
 \end{pmatrix}.
\]
The trace is three times the upper-right entry, as is the case directly for the endpoints. Substituting $r=3m-p$ into $pr-mq=1$ proves the remaining assertions.
\end{proof}
\begin{example}
The lower Christoffel representative $A^2BAB$ has
\[
 M=\begin{pmatrix}463&194\\284&119\end{pmatrix},
 \quad \frac{\tr M}{3}=194,\quad (5,13,194)\text{ a Markov triple}.
\]
It corresponds to the primitive vector $(3,2)$ in the $A,B$ alphabet. Its first-column ratio, $463/284=[1,1,1,1,2,2,1,1,2,2]$, is a different rational parameter.
\end{example}
\begin{theorem}[Level sizes of Cohn and Markov vertices]\label{thm:markovcounts}
Let $P_k$ and $C_k$ be the numbers of Cohn and Markov vertices at depth $k$ in the identity tree. Then
\[
 P_k=F_{k+1}\quad(k\ge0),\qquad
 C_0=0,\quad C_1=C_2=1,\quad C_k=\frac{\varphi(k)}2\quad(k\ge3),
\]
where $F_0=0$, $F_1=1$ and $\varphi$ denotes Euler's totient function.
\end{theorem}
\begin{proof}
A block $A$ has $R,L$ length two, and $B$ has length four. Thus $P_k$ counts compositions of $k$ into parts one and two, giving the Fibonacci recurrence and initial values $P_0=P_1=1$. For Markov vertices, the lower Christoffel word with $a$ horizontal steps and $b$ vertical steps is unique for each relatively prime pair $(a,b)$ of nonnegative integers not both zero, and the endpoints correspond to $(1,0),(0,1)$. At depth $k$ the pair satisfies $a+2b=k$. For $k\ge3$, the solutions are in bijection with $1\le b<k/2$ and $\gcd(b,k)=1$. Pairing the reduced residues $b$ and $k-b$ gives $\varphi(k)/2$.
\end{proof}

\begin{table}[ht]
\centering
\begin{tabular}{lrrrrrrrr}
\toprule
Depth $k$&1&2&3&4&5&6&7&8\\
\midrule
All vertices&4&16&64&256&1024&4096&16384&65536\\
$K_k$&2&6&20&70&252&926&3460&13110\\
$P_k$&1&2&3&5&8&13&21&34\\
$C_k$&1&1&1&1&2&1&3&2\\
\bottomrule
\end{tabular}
\medskip
\caption{Comparison of the four levels. The last row counts distinguished matrices, not distinct Markov numbers.}
\label{tab:counts}
\end{table}
\begin{proposition}[Ancestor edges inside the Cohn monoid]\label{prop:cohnedges}
The only edges of the ancestor forest having both endpoints in $P$ are
\[
 E\longrightarrow A\longrightarrow B.
\]
The induced subgraph on Markov vertices has the single nontrivial edge $A\to B$.
\end{proposition}
\begin{proof}
Both displayed edges are immediate. Let a Cohn word have at least two $A,B$ letters. If it starts in $A=RL$, the ancestor word starts with $L$, hence is not in $P$. If it starts in $B=RRLL$, the ancestor word starts with $RLL$. No concatenation of the blocks $RL,RRLL$ begins with $RLL$. The prefix survives deletion of the terminal letter because there are at least two blocks. Thus no other parent belongs to $P$. The Christoffel representatives are contained in $P$ and include $A,B$.
\end{proof}
This contrasts with the connected binary Nielsen tree. In particular the Cohn language, the Christoffel language and the zero-coloured language have three distinct induced ancestor geometries. The ratios $P_k/4^k$ and $C_k/4^k$ tend to zero. In contrast, the zero-coloured language has relative density $1/6$ in the even-length forest.

\subsection{Boundary normalization of the known \texorpdfstring{$q$}{q}-Markov equation}
Uniform specialization gives a multiplicative normalization
that can be compared with the existing theory of $q$-Cohn matrices.
Put $\Delta_q=\operatorname{diag}(1,q)$ and for a nonempty word define
\[
 \mathcal M_q(w)=q^{-|w|/2}\mathcal B(w)(q,\ldots,q)\Delta_q,
 \qquad \mathcal M_q(\varnothing)=E.
\]
Then $\mathcal M_q(w)$ is the product, in word order, of
$q^{-1/2}R\Delta_q$ and $q^{-1/2}L\Delta_q$. It has determinant one over
$\mathbb Z[q^{1/2},q^{-1/2}]$; for even words only integral powers
are needed. The extra $\Delta_q$ supplies the missing interface weight
under concatenation.

\begin{proposition}[Known trace identity in boundary normalization; {\cite[Theorem 2.4 and Remark 2.5]{KogisoMarkov}}]\label{prop:qtrace}
Set $A_q=\mathcal M_q(RL)$, $B_q=\mathcal M_q(R^2L^2)$.
For any Christoffel pair obtained from $(A_q,B_q)$ by the two
Nielsen operations $(U,V)\mapsto(U,UV),(UV,V)$, put
$x=\tr U$, $y=\tr V$, $z=\tr UV$. Then
\[
 x^2+y^2+z^2-xyz=2-q^3-q^{-3}.
\]
At $q=1$ division of the traces by $3$ recovers the ordinary
Markov equation.
\end{proposition}
\begin{proof}
The matrices lie in $\SL_2$ by construction. Direct multiplication gives
\[
 A_q=\begin{pmatrix}(q+1)/q&q\\1&q\end{pmatrix},\qquad
 B_q=\begin{pmatrix}
 (q^3+2q^2+q+1)/q^2&q^2+q\\q+1&q^2
 \end{pmatrix}.
\]
In particular their commutator has trace $-q^3-q^{-3}$.
Fricke's identity gives the asserted formula for the initial pair.
The Nielsen operations preserve the conjugacy class of the commutator
(up to conjugation), or equivalently replace one trace by the other
root of the quadratic trace equation. The same formula follows at
every step. At $q=1$, $A_q=A$ and $B_q=B$.
\end{proof}
The two displayed generators are exactly those of \cite[Theorem 2.4]{KogisoMarkov} after replacing $q$ by $q^{-1}$. Moreover $2-q^3-q^{-3}=-[3]_q^2(q-1)^2/q^3$, with $[3]_q=1+q+q^2$. Consequently division by $[3]_q^2$ and the substitution $(x,y,z)=[3]_q(X,Y,Z)$ give
\[
 X^2+Y^2+Z^2+(q-1)^2/q^3=[3]_qXYZ.
\]
This is the previously established $q$-Markov equation, not a new result. The comparison merely identifies the normalization of our boundary matrix; see also \cite{Oguz,EJMO}.

\section{Future problems}
The following questions concern the remaining extremal and polynomial issues.
\begin{problem}[General central words]
Determine $n_{\min}(w,h)$ and $n_{\min}^{\mathrm{sep}}(w,h)$ for arbitrary mixed central words. In particular, classify when separability changes the minimum and characterize optimal four-coordinate realizations. Is $n_{\min}(w,h)=n_{\min}^{\mathrm{sep}}(w,h)$ for every pair $(w,h)\ne(\varnothing,1)$? By Theorems~\ref{thm:sharpasm} and~\ref{thm:nonsep} and Corollary~\ref{cor:constant-words}, this holds for empty and constant words. A finite search also confirms it for $1\le|w|\le5$ at $h=1$ and for $1\le|w|\le3$ at $h=2$.
\end{problem}
\begin{problem}[Coherent conditioning]
Can the threshold conditions isolating each convex copy in one ambient ASM polynomial be chosen compatibly with the ancestor operation, so that the polynomial grid is recovered by a coherent system of extraction operators and monomial gauges?
\end{problem}

\medskip
\noindent\textbf{Acknowledgments.}
This research was initially inspired by a suggestion of Fumihiro Sato and by discussions with Hiroaki Nakamura and Michihisa Wakui. The author expresses sincere gratitude to them.

\medskip
\noindent\textbf{AI assistance.}
ChatGPT assisted with English editing, mathematical exploration and computational checks. Claude (Anthropic) was used for critical reading of earlier drafts and for editing the \LaTeX{} source. It supplied the configuration for $w=LLRR$ at depth one, numerical evidence for the unrestricted minimum at the identity root, the finite search reported in the first problem above, and a draft of the statement and proof of Theorem~\ref{thm:short-constant}, its corollary and the remark following it. The author is responsible for the mathematical content, citations and final submitted version.


\begin{thebibliography}{99}
\bibitem{Aigner} M. Aigner, \emph{Markov's Theorem and 100 Years of the Uniqueness Conjecture}, Springer, 2013.
\bibitem{Cohn} H. Cohn, Approach to Markoff's minimal forms through modular functions, Ann. of Math. (2) \textbf{61} (1955), 1--12.

\bibitem{EJMO} S. Evans, P. Jouteur, S. Morier-Genoud and V. Ovsienko, On $q$-deformed Markov numbers. Cohn matrices and perfect matchings with weighted edges, arXiv:2507.19080.
\bibitem{Han} S. Han, A. M. Masuda, S. Singh and J. Thiel, The $(u,v)$-Calkin--Wilf forest, Int. J. Number Theory \textbf{12} (2016), 1311--1328.
\bibitem{KogisoMarkov} T. Kogiso, $q$-Deformations and $t$-deformations of Markov triples, arXiv:2008.12913v3 (2020).
\bibitem{KogisoInterval} T. Kogiso, Convex extraction and boundary determinants of order-ideal polynomials, with applications to type $A$ friezes and alternating sign matrices, arXiv:2612.38378v1 (2026), \url{https://arxiv.org/abs/2612.38378}.
\bibitem{KW1} T. Kogiso and M. Wakui, A bridge between Conway--Coxeter friezes and rational tangles through the Kauffman bracket polynomials, J. Knot Theory Ramifications \textbf{28} (2019), no. 14, 1950083.
\bibitem{KW2} T. Kogiso and M. Wakui, A characterization of Conway--Coxeter friezes of zigzag type by rational links, Osaka J. Math. \textbf{59} (2022), 341--362.
\bibitem{MasonTuite} G. Mason and M. P. Tuite, Vertex operators and modular forms, in \emph{A Window into Zeta and Modular Physics}, MSRI Publications \textbf{57}, Cambridge University Press, 2010, 183--278.
\bibitem{MOT} S. Morier-Genoud, V. Ovsienko and S. Tabachnikov, $\SL_2(\Z)$-tilings of the torus, Coxeter--Conway friezes and Farey triangulations, L'Enseign. Math. \textbf{61} (2015), 71--92.
\bibitem{Nathanson} M. B. Nathanson, A forest of linear fractional transformations, Int. J. Number Theory \textbf{11} (2015), 1275--1299.
\bibitem{NathansonFree} M. B. Nathanson, Free monoids and forests of rational numbers, Discrete Appl. Math. \textbf{216} (2017), 662--669.
\bibitem{Oguz} E. Kantarc\i{} O\u{g}uz, Oriented posets, rank matrices and $q$-deformed Markov numbers, Discrete Math. \textbf{348} (2025), 114256.
\bibitem{Reut} C. Reutenauer, Christoffel words and Markoff triples, Integers \textbf{9} (2009), 327--332.
\bibitem{Short} I. Short, Classifying $\SL_2$-tilings, Trans. Amer. Math. Soc. \textbf{376} (2023), 1--38.
\bibitem{Striker} J. Striker, A unifying poset perspective on alternating sign matrices, plane partitions, Catalan objects, tournaments, and tableaux, Adv. Appl. Math. \textbf{46} (2011), 583--609.
\end{thebibliography}
\end{document}